\documentclass[11pt]{amsart}
\usepackage{%
  mathtools,  
  amssymb,    
  amsthm,     
  amsfonts,   
  graphicx,
  float,
  color,
  xcolor,
  tikz,
  tikz-cd,
  mathrsfs,   
  etoolbox    
}

\definecolor{darkred}{rgb}{0.75,0,0}
\def\customcitecolor{darkred}
\def\customlinkcolor{darkred}

\usepackage[%
    colorlinks,
    citecolor=\customcitecolor,%
    linkcolor=\customlinkcolor,%
    urlcolor=\customlinkcolor%
]{hyperref}

\usepackage[capitalise,nameinlink,noabbrev]{cleveref}

\usepackage[margin=1in]{geometry}

\usepackage[final,nopatch=footnote]{microtype}

\theoremstyle{definition}
\newtheorem{theorem}{Theorem}[section]
\numberwithin{theorem}{section} 
\numberwithin{equation}{section} 

\usepackage{mfirstuc}
\newcommand{\capitalizename}[1]{\makefirstuc{#1}}

\newcommand{\defthm}[1]{%
  \newtheorem{#1}[theorem]{\capitalizename{#1}}%
}

\newcommand{\defthms}[1]{%
  \forcsvlist{\defthm}{#1}%
}

\defthms{%
  answer,assumption,claim,conjecture,construction,corollary,
  counterexample,definition,digression,discussion,example,
  examples,exercise,fact,goal,idea,intuition,lemma,
  motivation,notation,note,proposition,question,remark,setup,
  slogan,strategy,terminology,upshot%
}

\Crefname{notation}{Notation}{Notations}
\Crefname{question}{Question}{Questions}
\Crefname{terminology}{Terminology}{Terminologies}

\newcommand{\deftextcommand}[1]{%
  \expandafter\providecommand\csname #1\endcsname{\mathrm{#1}}%
}
\newcommand{\deftextcommands}[1]{%
    \forcsvlist{\deftextcommand}{#1}%
}

\deftextcommands{ab,alg,an,ann,Aut,BG,BGL,Bl,BO,BP,BSL,BSO,BSp,BSU,BU,can,cd,cdh,CH,cl,coBar,codim,codom,coeq,coev,cof,cofib,coker,colim,coim,cone,conj,const,coTor,cyc,diag,Desc,dg,Disc,disc,Div,dual,eff,EKL,End,eq,ess,et,Et,EU,ev,Ex,ex,Exc,Ext,fib,Fix,Fl,fppf,fpqc,Frac,Frob,Fun,Gal,gen,GL,gp,Gr,gr,GW,Her,Ho,hocofib,hocolim,hofib,holim,Hom,id,Idem,im,incl,Ind,ind,inj,Inn,Inv,inv,iso,Jac,KGL,kgl,KH,KO,ko,KQ,kq,KR,KSp,KU,ku,Lan,Map,map,MGL,MO,Mor,mor,MSL,MSO,MSp,MSU,MU,mult,MUP,Nm,ob,obj,op,Orb,ord,Out,perf,Perm,PGL,Pic,pr,pre,Proj,proj,prom,PSL,quot,Ran,rank,Res,res,RO,sep,sgn,SH,sig,Sing,SL,SO,soc,Sp,Span,Spec,Spin,spn,Sq,st,Stab,SU,supp,Supp,Syl,syl,Sym,syn,SYT,TC,td,Th,THH,Tor,Tot,TP,TR,Tr,tr,triv,univ,var,veff,vol,Wel,Wr,Zar}

\deftextcommands{Ab,Aff,Alg,Ani,Bimod,CAlg,Cat,CDGA,CG,CGWH,Ch,CMon,coAlg,Coh,CommRing,ConjSub,coMod,Cor,Corr,CoSh,CRing,CW,Field,Fin,FinSet,Gpd,Grp,Grpd,Grph,Kan,Kar,LMod,Mfld,Mod,NAlg,Ouv,Perf,Poset,Pr,Pre,PSh,PShv,qCat,QCoh,Rep,Ring,RMod,sAb,Sch,Set,SH,Sh,Shv,Sm,Sp,Spc,Spectra,sPre,sSet,sShv,Stack,Sub,Top,Tors,Var,Vect}

\newcommand{\defblackboardletter}[1]{%
  \expandafter\providecommand\csname #1\endcsname{\mathbb{#1}}
}
\newcommand{\defblackboardletters}[1]{%
  \forcsvlist{\defblackboardletter}{#1}%
}

\defblackboardletters{A,C,F,P,Q,R,Z}

\providecommand{\pb}{\arrow[dr,phantom,"\lrcorner" very near start]}

\providecommand{\xto}[1]{\xrightarrow{#1}}

\makeatletter
\newcommand*{\da@rightarrow}{\mathchar"0\hexnumber@\symAMSa 4B }
\newcommand*{\da@leftarrow}{\mathchar"0\hexnumber@\symAMSa 4C }
\newcommand*{\xdashto}[2][]{%
  \mathrel{%
    \mathpalette{\da@xarrow{#1}{#2}{}\da@rightarrow{\,}{}}{}%
  }%
}
\newcommand*{\da@xarrow}[7]{%
  \sbox0{$\ifx#7\scriptstyle\scriptscriptstyle\else\scriptstyle\fi#5#1#6\m@th$}%
  \sbox2{$\ifx#7\scriptstyle\scriptscriptstyle\else\scriptstyle\fi#5#2#6\m@th$}%
  \sbox4{$#7\dabar@\m@th$}%
  \dimen@=\wd0 %
  \ifdim\wd2 >\dimen@
    \dimen@=\wd2 %
  \fi
  \count@=2 %
  \def\da@bars{\dabar@\dabar@}%
  \@whiledim\count@\wd4<\dimen@\do{%
    \advance\count@\@ne
    \expandafter\def\expandafter\da@bars\expandafter{%
      \da@bars
      \dabar@ 
    }%
  }%
  \mathrel{#3}%
  \mathrel{%
    \mathop{\da@bars}\limits
    \ifx\\#1\\%
    \else
      _{\copy0}%
    \fi
    \ifx\\#2\\%
    \else
      ^{\copy2}%
    \fi
  }%
  \mathrel{#4}%
}
\makeatother

\providecommand{\RP}{{\mathbb{R}\text{P}}}

\RequirePackage{bbm}

\RequirePackage{pict2e,picture}
\makeatletter
\DeclareRobustCommand{\DDelta}{{\mathpalette\bb@Delta\relax}}
\newcommand{\bb@Delta}[2]{%
  \begingroup
  \sbox\z@{$\m@th#1\Delta$}%
  \dimendef\Dht=6 \dimendef\Dwd=8
  \setlength{\Dwd}{\wd\z@}%
  \setlength{\Dht}{\ht\z@}%
  \begin{picture}(\Dwd,\Dht)
  \put(0,0){$\m@th#1\Delta$}
  \put(.42\Dwd,.7\Dht){\line(10,-26){.25\Dht}}
  \end{picture}%
  \endgroup
}

\let\emptyset\varnothing

\usepackage[centertableaux]{ytableau}

\newcommand{\smallydiagram}[1]{{%
    \ytableausetup{boxsize=0.3em}%
    \ydiagram{#1}%
}}

\renewcommand{\square}{\smallydiagram{1}}

\usetikzlibrary{arrows.meta,decorations.markings}

\tikzset{
  orient/.style={
    decoration={markings,
      mark=between positions {0.5*#1} and {\pgfdecoratedpathlength} step {#1}
           with {\arrow{Stealth[length=2.5mm]}}},
    postaction={decorate}},
  orient/.default=2cm}

\usepackage{tabularx}
\newcolumntype{Y}{>{\centering\arraybackslash}X}

\title{Lines on real quintic threefolds}
\author{Thomas Brazelton}

\renewcommand{\P}{\mathbb{P}}

\newcommand{\QF}{\text{Q}}

\begin{document}
\begin{abstract}
It is well-known that a generic complex quintic threefold has exactly 2875 lines. For a real quintic threefold, work of Finashin-Kharlamov and Okonek-Teleman shows that at least 15 of the 2875 lines must be defined over the reals. We answer the question, floated explicitly by Sottile some 25 years ago, of how many of the 2875 lines can be real.
\end{abstract}
\maketitle

\section{Introduction}
In 1849, Salmon and Cayley proved that there are 27 lines on a smooth complex cubic surface \cite{cayleyTripleTangentPlanes1849}, and not a decade later Schl\"afli had established the possible counts over the reals: a real smooth cubic surface can have 3, 7, 15 or 27 real lines \cite{schlafliAttemptDetermineTwentyseven1858}. Schubert established the count of 2875 lines on a generic quintic threefold \cite[p.~72]{schubertDiendimensionaleVerallgemeinerungAnzahlen1886} - this was made rigorous in the 20th century (see e.g. \cite{Harris-Galois,katzFinitenessRationalCurves}). Nevertheless the analogous question of reality has not been resolved. The problem of how many of the 2875 lines can be real was floated explicitly as an open question by Sottile in \cite[\S3.1]{sottile-survey}. To our knowledge the only progress towards this result is work of Finashin and Kharlamov and parallel work of Okonek and Teleman which yields a lower bound of 15 real lines on a real quintic threefold \cite{finashinAbundanceRealLines2013a,okonekIntrinsicSignsLower2014}. While neither set of authors explore whether this bound is sharp, we will see that it is.

Unlike lines on cubic surfaces, the Galois group of lines on quintic threefolds is full symmetric \cite{Harris-Galois}. Thus we may expect the lower bound coming from signed real enumerative geometry to be the only constraint (c.f. the discussion in \cite[\S5.1]{finashinAbundanceRealLines2013a}), and indeed this is true. Our main result is:

\begin{theorem}\label{thm:main} Let $d$ be any odd number with $15\le d\le 2875$. Then there exists a real quintic threefold with exactly $d$ real lines and $2875-d$ complex lines.
\end{theorem}
The proof strategy is straightforward: by analyzing the space of generic real quintic threefolds, we can prove a wall-crossing argument that shows every odd number between a minimum and maximum value is attained (\Cref{lem:all-d-odd}). We then numerically certify the lower bound of 15 is attained (\Cref{thm:low}), and the upper bound is 2875 is attained as well (\Cref{thm:high}).

\subsection{On certification} Attached to this project is an AI-assembled repo with a short \texttt{python-flint} installation. Working with exact dyadic rational coefficients for our quintic threefolds we can certify the provided lines are distinct, and either real or complex, as needed:
\begin{center}
    \url{https://github.com/tbrazel/real-quintic-threefolds}
\end{center}

\subsection{Acknowledgements} This paper was written while the author was a postdoc at SLMath. The code used to hunt for the quintic with all real lines was run on SLMath's high-performance cluster for about a month (an estimated 23,000 core-hours). AI was used to dramatically speed up the code written for this search. The author would like to thank Taylor Brysiewicz, Frank Sottile, and Michael Zeng for helpful conversations about this and related work.

\section{Geometric setting}

Recall that a \emph{quintic threefold} is the vanishing locus of a degree 5 polynomial $F(x_0,x_1,x_2,x_3,x_4)$ in 5 projective variables, yielding a three-dimensional variety $V(F) \subseteq \P^4$. A generic quintic threefold over the complex numbers contains exactly 2875 lines, however ``generic'' here does not mean smooth, unlike the setting of lines on cubic surfaces. We will see an explicit example in more detail later: the Fermat quintic threefold is smooth (\Cref{def:fermat}) but Albano and Katz established that it has infinitely many lines \cite{albanoLinesFermatQuintic2022}. Our first goal is then to analyze the geometry of the space of those quintic threefolds containing exactly 2875 lines. We work over the complex numbers for most of this section, until specified.

Let $V_5 = \C[x_0,x_1,x_2,x_3,x_4]_{(5)}\cong \C^{126}$ be the space of homogeneous quintic forms in five variables. The parameter space of quintic threefolds is then $\P(V_5) = \P^{125}$. Within this parameter space, we have the following subspace of interest:

\begin{notation} We let $\QF \subseteq \P^{125}$ denote the moduli space of quintic threefolds $X$ which have exactly 2875 distinct lines.
\end{notation}

Our goal for this section is to better understand what $\QF$ is. The main result of this section is:
\begin{lemma}
\label{lem:QF}
We have that $\QF$ is open in $\P^{125}$ and its complement $D:=\P^{125}\setminus \QF$ is an irreducible hypersurface. Moreover if $D^\circ \subseteq D$ is the locus of quintic threefolds with exactly 2874 lines, one of which has mutiplicity two and the remaining 2873 are reduced, then $D$ is smooth along $D^\circ$ and $D\setminus D^\circ$ has codimension $\ge 2$ in $\P^{125}$.
\end{lemma}
As a corollary of this, we obtain a wall-crossing lemma which provides us the possible number of real lines on a quintic threefold in $\QF(\R)$ in terms of a minimum and maximum.

\begin{lemma}
\label{lem:all-d-odd}
Let $N_\text{min}$ and $N_\text{max}$ be the minimum and maximum number of real lines on quintic threefolds in $\QF$. Then for any odd number $d$ with $N_\text{min} \le d \le N_\text{max}$, there exists a quintic threefold $X\in \QF(\R)$ with exactly $d$ real lines.
\end{lemma}
\begin{proof} Let $X_\text{min}$ and $X_\text{max}$ be choices of quintic threefolds in $\QF(\R)$ attaining the minimum and maximum number of lines, and let $\gamma\colon [0,1] \to \RP^{125}$ be a continuous map starting at $X_{\text{min}}$ and ending at $X_\text{max}$. We can homotope $\gamma$ so that it misses $D\setminus D^\circ$ and crosses $D^\circ$ transversely at each point. Therefore the number of real lines changes by $\pm 2$ each time $\gamma$ crosses $D$. Thus every odd value between $N_\text{min}$ and $N_\text{max}$ is attained along the path.
\end{proof}
The remainder of this section is devoted to proving \Cref{lem:QF}. In \Cref{sec:lower} we computationally certify that $N_\text{min} = 15$ and in \Cref{sec:upper} we certify that $N_\text{max} = 2875$, proving \Cref{thm:main}.

\subsection{The incidence variety of lines on quintic threefolds}

A line $\ell \subseteq \P^4$ can be considered as a point on the Grassmannian $\Gr(2,5)$. Letting $\mathcal{S}$ denote the tautological rank two subbundle, we have a natural short exact sequence of vector bundles over the Grassmannian:
\begin{align*}
    0 \to K \to V_5 \otimes \mathcal{O}_\Gr \xto{\text{res}} \Sym^5\mathcal{S}^\vee \to 0.
\end{align*}
Here the morphism $\text{res}$ takes a form $F$ and a line $\ell$ and returns the restricted quintic form $F_{|\ell}$, and $K$ is defined to be its kernel. It is clear that $\text{res}$ is surjective at every $\ell$, so $K$ is a subbundle of rank 120. Projectivizing $K$, we obtain the incidence variety of lines on quintic threefolds, which we call $I$ as in \cite{Harris-Galois}:
\begin{align*}
    I:= \mathbb{P}(K) = \{(F,\ell) \in \P^{125} \times \Gr(2,5) \mid F_{\ell}=0\}.
\end{align*}
This is a $\P^{119}$-bundle over $\Gr(2,5)$ hence smooth and irreducible of dimension 125 (c.f.~\cite[p.~713]{Harris-Galois}). An equivalent way to describe $I$ is as follows:

\begin{remark} Let $E = \mathcal{O}_{\P^{125}}(1) \boxtimes \Sym^5\mathcal{S}^\vee$ on $\P^{125}\times \Gr(2,5)$. This has a canonical section $\sigma(F,\ell) = F_{\ell}$. Then $I=Z(\sigma)$ as subschemes of $\P^{125}\times \Gr(2,5)$.
\end{remark}

\begin{remark} Let $\pi \colon I \to \P^{125}$ denote projection off of the incidence variety. Then $\QF$ is the sublocus of $\P^{125}$ over which $\pi$ is \'etale.
\end{remark}

In other words, if $R_\pi$ denotes the ramification locus of $\pi$, then $\QF = \P^{125} \setminus \pi(R_\pi)$. We therefore want to better understand where $\pi$ ramifies. As $R_\pi$ is the vanishing of a section of a line bundle (namely $d\pi$), and this section is not identically zero but also admits a vanishing locus, it is clear that $R_\pi \subseteq I$ is a divisor.

\begin{proposition} There is a short exact sequence of vector bundles on $I$, given by
\begin{equation}\label{eqn:SES-on-I}
\begin{aligned}
    0 \to TI \xto{d\pi \oplus d\pi'} T\P^{125} \oplus T\Gr(2,5) \xto{d\sigma}E_{|I} \to 0.
\end{aligned}
\end{equation}
\end{proposition}
\begin{proof} Since restriction along a line is surjective, we have that $d\sigma$ is surjective along $I$.
\end{proof}
Observe that $d\sigma$ has two components, as it is a map out of a coproduct. We write $\beta$ for the component at the tangent bundle
\begin{align*}
    \beta \colon T\Gr(2,5) \to E_{|I}.
\end{align*}
This is a square map, i.e. it is between rank six vector bundles over $I$. A cute abelian categories trick lets us describe $R_\pi$ in terms of $\beta$:

\begin{proposition}\label{prop:Rpi-is-deg-locus-of-beta}
Scheme-theoretically, we have that $R_\pi$ is equal to degeneracy locus of $\beta$.
\end{proposition}
\begin{proof} By \Cref{eqn:SES-on-I} and the snake lemma, we have that $\coker(d\pi) \cong \coker(\beta)$. Since both $d\pi$ and $\beta$ are square, their degeneracy loci are cut out as the zeroth Fitting ideal of their cokernels, which are isomorphic. Thus the result follows by \cite[07Z8]{Stacks}.
\end{proof}
As an immediate corollary, we can get the divisor class of $R_\pi$ if we like:

\begin{corollary} 
We have that
\begin{align*}
    [R_\pi] = 10 \square + 6h,
\end{align*}
where $\square$ is the pullback of the codimension one Schubert variety on $\Gr(2,5)$, and $h$ is the hyperplane class in $\P^{125}$.
\end{corollary}
\begin{proof} This follows by the Porteous-Thom formula:
\begin{align*}
    [R_\pi] = c_1(E) - c_1(T\Gr(2,5)) = (15\square + 6h) - 5\square = 10\square + 6h.
\end{align*}
\end{proof}

We now proceed to argue that $R_\pi$ only has one component, i.e. it is irreducible. We do this by exhibiting a proper map $R' \to R_\pi$ from some variety $R'$ we will define, which is easier to analyze. We call $R'$ the \emph{space of ramification directions}.

\subsection{The space of ramification directions}
We want to build a space, call it $R'$, which captures not just the ramification of $\pi$ but also some tangential information about how it ramifies, and we will use this to better understand $R_\pi$.

We have seen that $R_\pi$ is given by those points where $\beta_{(F,\ell)}$ has nonzero kernel. Letting $q \colon \P T\Gr(2,5) \to \Gr(2,5)$ be the projection map, we have a bundle map
\begin{align*}
    \Psi \colon q^\ast K \otimes \mathcal{O}_{\P T\Gr}(-1) &\to q^\ast \Sym^5 \mathcal{S}^\vee \\
    F \otimes v &\mapsto \beta_{(F,\ell)}(v).
\end{align*}
If $(\ell,[v]) \in \P T_\ell \Gr(2,5)$ then we can write
\begin{align*}
    \Psi_v \colon K_\ell &\to \Sym^5 \mathcal{S}_\ell^\vee \\
    F &\mapsto \beta_{(F,\ell)}(v).
\end{align*}
This is well-defined (it doesn't depend on scaling $v$) so its rank and kernel are well-defined - this observation will be important soon.

We can let $M = \P(q^\ast K)$, which is alternatively described as a pullback:
\[\begin{tikzcd}
    M\rar\dar["p" left]\pb & I\dar \\
    \mathbb{P}(T\Gr(2,5))\rar["q" below] & \Gr(2,5).
\end{tikzcd}\]
As a $\P^5$-bundle over $I$, it is clear that $M$ is smooth, projective, and irreducible of dimension 130.

Let's look at $M$ a bit closer. A point in $M$ is a triple $([F],\ell,[v])$, where $F\in V_5$, $\ell$ is a line contained on $V(F)$, and $v\in T_\ell \Gr(2,5)$ is a tangent direction to the line. The variety $M$ carries two tautological line bundles:
\begin{enumerate}
    \item $\mathcal{O}_M(-1)$: the tautological line bundle whose fiber is $F$, it is pulled back from $\mathcal{O}_{\P^{125}}(-1)$
    \item $p^\ast \mathcal{O}_{\P T\Gr}(-1)$, whose fiber is $v$.
\end{enumerate}
By pulling $\Psi$ back to $M$ along $p$, it induces a section of the rank six bundle
\begin{align*}
    \mathcal{O}_M(1) \otimes p^\ast \mathcal{O}_{\P T\Gr}(1) \otimes p^\ast q^\ast \Sym^5 \mathcal{S}^\vee.
\end{align*}
Let $R'$ be the zero scheme of this section. As a set,
\begin{align*}
    R' = \{([F],\ell,[v])\in M \mid \beta_{(F,\ell)}(v) = 0\}.
\end{align*}
As a scheme it is locally cut out by six equations in $M$. We name the projections off of $R'$, call them $q_1$ and $q_2$:
\begin{align*}
    q_1 \colon R' &\to I \\
    q_2 \colon R' &\to \mathbb{P}T\Gr(2,5).
\end{align*}
\begin{proposition} We have that $q_1(R') = R_\pi$ as sets.
\end{proposition}
\begin{proof} A point $([F],\ell,[v])$ lies in $R'$ exactly when $\beta_{(F,\ell)}(v) = 0$, and since $v\ne 0$ this is equivalent to saying that $([F],\ell)\in R_\pi$ by \Cref{prop:Rpi-is-deg-locus-of-beta}.
\end{proof}
To study $R'$ we look at the other projection $q_2$ landing in $\P T\Gr(2,5)$. We first remark that we can stratify this target space.

\begin{notation} A point $v \in T_\ell \Gr(2,5)$ can be viewed as a $2\times 3$ matrix under the isomorphism $T_\ell\Gr(2,5) \cong \Hom(\mathcal{S}_\ell, \C^5/\mathcal{S}_\ell)$. Thus $v$ has a well-defined \emph{rank}. This stratifies the total space of the projective tangent bundle as
\begin{align*}
    \mathbb{P}T\Gr(2,5) = P_2 \amalg P_1,
\end{align*}
where $P_r$ is the space of rank $r$ tangent directions.
\end{notation}

\begin{proposition} We have that $P_1 \subseteq \P T\Gr(2,5)$ is closed, and is a $\P^1\times\P^2$-bundles over $\Gr(2,5)$, hence dimension 9. Its complement $P_2$ is open and irreducible, of dimension 11.
\end{proposition}
\begin{proof} We have that $P_1$ is closed since it is cut out by $2\times 2$-minors. The fiber of $P_1$ over a point in the Grassmannian is the space of $2\times 3$ matrices of rank one up to scaling, which is a Segre variety $\P^1\times \P^2$.
\end{proof}

\begin{proposition} We have that $R' = q_2^{-1}(P_1) \cup q_2^{-1}(P_2)$, where:
\begin{enumerate}
    \item $q_2^{-1}(P_1)$ has dimension $\le 123$
    \item $q_2^{-1}(P_2)$ is a $\P^{113}$-bundle over $P_2$, hence nonempty and irreducible of dimension $124$
\end{enumerate}
\end{proposition}
\begin{proof} Working locally, we can see that the rank of $\Psi_v$ is 5 if and only if $v\in P_1$, and the rank of $\Psi_v$ is 6 if and only if $v\in P_2$.

The kernel of $\Psi$ over $P_1$ is a subbundle of rank 115, so $\dim q_2^{-1}(P_1) = 9+114 = 123$. Similarly, the kernel of $\Psi$ over $P_2$ is a subbundle of rank 114, and $q_2^{-1}(P_2)$ is its projectivization, from which the result follows.
\end{proof}

\begin{corollary} We have that $R'$ is irreducible of dimension 124, and therefore $R_\pi$ is irreducible.
\end{corollary}
\begin{proof} Since $M$ is smooth and irreducible of dimension 130, and $R'$ is cut out by 6 equations locally, any irreducible component of $R'$ has dimension at least $124$. We can write $R' = q_2^{-1}(P_1) \cup \overline{q_2^{-1}(P_2)}$, and the dimension counts above show us that $R' = \overline{q_2^{-1}(P_2)}$, which is irreducible. Since $R_\pi$ is the image of $R'$ along a proper map, it is irreducible as well.
\end{proof}

From this we obtain:

\begin{proposition}\label{prop:D-is-irred-hypersurface} We have that $D \subseteq \P^{125}$ is an irreducible hypersurface.
\end{proposition}
\begin{proof}
Since $\pi$ is proper and $R_\pi$ is irreducible, we have that $D$ is closed and irreducible, of dimension $\le 124$. By proper pushforward and projection, we can compute that
\begin{align*}
    67000 = \int_I [R_\pi] \pi^\ast h^{124} = \int_{\P^{125}}\pi_\ast [R_\pi] \cdot h^{124}.
\end{align*}
The right hand vanishes if $D$ had dimension strictly less than 124, which is a contradiction. Thus $D$ is a hypersurface.
\end{proof}

\subsection{The proof of~\Cref{lem:QF}} Here we explore the locus $D^\circ \subseteq D$. It will be easier to work with a slightly different (but equivalent) definition of $D^\circ$ from what was stated in \Cref{lem:QF}.

\begin{definition} We will say that a point $p\in R_\pi$ is a \emph{simple ramification point} if the restricted map $\pi_{|R_\pi} \colon R_\pi \to \P^{125}$ is unramified at $p$.
\end{definition}

\begin{notation} We denote by $D^\circ$ the locus of those $F\in D$ so that $\pi^{-1}(F)$ is finite and meets $R_\pi$ in exactly one point, and that point is a simple ramification point.
\end{notation}

It is straightforward to see that $D^\circ$ is equivalently described as the locus of quintic threefolds with exactly 2874 lines, and by \cite[III.2]{Harris-Galois} we have that $D^\circ \ne \emptyset$. The definition above is easier to work with for our purposes, as we see in the following result:

\begin{proposition} We have that $D \setminus D^\circ$ is the union of three spaces:
\begin{enumerate}
    \item the space $D_\infty$ of quintic threefolds with infinitely many lines
    \item the space of quintic threefolds with a point in $R_\pi$ which is \emph{not} a simple ramification point (it ramifies to higher order)
    \item the space of quintic threefolds with more than one simple ramification point
\end{enumerate}
The first two spaces are closed (hence constructible), and the last is constructible, thus $D\setminus D^\circ$ is constructible.
\end{proposition}
\begin{proof}
Let $\Gamma \subseteq I$ be the locus of those $p$ for which $\dim_p\pi^{-1}\pi(p)\ge 1$. Then $\pi(\Gamma) = D_\infty$. We see that $\Gamma$ is closed by Chevalley upper semi-continuity, and $\pi(\Gamma)$ is closed (hence constructible) since $\pi$ is proper.

The space of quintic threefolds with worse ramification can be described as the ramification locus of $\pi$ along $R_\pi$, that is, the image of the support of $\Omega_{R_\pi/\P^{125}}$ under $\pi$. The support of a coherent sheaf is closed and $\pi$ is proper, hence this space is closed.

Finally, consider the space $W$ of pairs $(p,p') \in R_\pi \times_{\P^{125}} R_\pi$ with $p\ne p'$. This is a closed subscheme of $I\times I$, and the diagonal is closed in it since $I$ is separated. Thus $W$ is open in a closed set, hence locally closed. Since $W$ is finite type, the image of $W$ under the map $(p,p') \mapsto \pi(p)$ is constructible by Chevalley's theorem. Thus we are done.
\end{proof}

Thus $D\setminus D^\circ$ is a constructible proper subspace of $D$. If we can show that it is Euclidean closed, it will be Zariski closed as well, giving us a handle on its codimension as needed for \Cref{lem:QF}.

\begin{proposition}\label{prop:D-smooth-along-Dcirc}
Let $F\in D^\circ$ and let $p$ be the unique point of $\pi^{-1}(F)\cap R_\pi$. Then:
\begin{enumerate}
    \item $R_\pi$ is smooth at $p$, and $\ker d\pi_p$ is a line transverse to $T_pR_\pi$;
    \item $D$ is smooth at $F$, and near $p$ the map $\pi|_{R_\pi}$ is an isomorphism onto $D$.
\end{enumerate}
\end{proposition}
\begin{proof}
Since $\pi|_{R_\pi}$ is unramified at $p$, we have that $d(\pi|_{R_\pi})_p\colon T_pR_\pi\to T_F\P^{125}$ is injective, thus $T_pR_\pi\cap\ker d\pi_p = 0$. Since $p\in R_\pi$, $\ker d\pi_p\neq 0$, so $T_pR_\pi\subsetneq T_pI$. But $R_\pi$ is cut out by the single equation $\det d\pi$ in the $125$-dimensional manifold $I$, so $\dim T_pR_\pi\geq 124$. Hence $\dim T_pR_\pi = 124$. This means $d(\det d\pi)_p\neq 0$, so $R_\pi$ is smooth (in particular reduced) at $p$. Since $\ker d\pi_p$ meets the hyperplane $T_pR_\pi$ trivially, it is a line transverse to it. This proves (1).

For (2): by (1) and the injectivity above, $\pi|_{R_\pi}$ is an immersion of complex manifolds at $p$. So there is an open neighborhood $N$ of $p$ in $R_\pi$ that $\pi$ maps isomorphically onto a $124$-dimensional complex submanifold of some open set $V\ni F$. Since $\pi$ is proper and $\pi^{-1}(F)\cap R_\pi=\{p\}$, after shrinking $V$ we have $\pi^{-1}(V)\cap R_\pi\subseteq N$.  Thus $D\cap V = \pi(R_\pi\cap\pi^{-1}(V)) = \pi(N)\cap V$ is a smooth hypersurface in $V$.
\end{proof}

\begin{proposition} We have that $D^\circ \subseteq D$ is Euclidean open.
\end{proposition}
\begin{proof} By the stratification of $D\setminus D^\circ$ above, we know that the space of quintics with infinitely many lines and those with worse ramification at a single line are both Zariski closed, hence Euclidean closed. Thus it suffices to argue that no point in $D^\circ$ is a limit of points in $\pi(W)$. Indeed suppose towards a contradiction we had a quintic threefold $F_0$ with a single doubled line $p_0 \in \pi^{-1}(F_0)$, and a sequence of quintic threefolds $F_k \in \pi(W)$ with $\lim_{k\to\infty} F_k = F_0$. Then for each $k$ we have distinct points $p_k \ne p_k'$ in $\pi^{-1}(F_k) \cap R_\pi$. Passing to the limit, they both converge to $p_0$, however $\pi_{|R_\pi}$ is locally injective near $p_0$, so this is a contradiction.
\end{proof}

Thus $D\setminus D^\circ$ is a Euclidean closed subset of $D$, and it is constructible, thus it is Zariski closed. It is furthermore proper, hence it has dimension $\le 123$. This ends the proof of \Cref{lem:QF}. As a curiosity, we have for free that:

\begin{remark}
The proof of \Cref{prop:D-smooth-along-Dcirc} establishes that $\pi_{|R_\pi}$ is a local isomorphism near points lying over $D^\circ$, and we can see it is generically finite of degree 1, thus it is birational. Since $R_\pi$ is generically reduced, this tells us that $\pi_*[R_\pi]=[D]$, and the computation in \Cref{prop:D-is-irred-hypersurface} gives $\deg D = 67000$.
\end{remark}

\section{Regarding certification}

The reader who is versed in numerical certification can safely skip this section - we take the opportunity to spell out the main ideas for the uninitiated.

By \Cref{lem:all-d-odd}, the main result in this paper distills down to finding an explicit quintic threefold in $\QF(\R)$ with 15 real lines, and another with 2875 real lines. Suppose we had found an equation we believed worked - how would we guarantee that it is correct? This is the kind of problem numerical algebraic geometry is equipped to answer.

Our real quintic threefold is considered as a section of the vector bundle $\Sym^5\mathcal{S}^\vee \to \Gr(2,5)$ which, after restricting to an affine chart on the Grassmannian, gives a real algebraic map $\R^6 \to \R^6$. We want to guarantee all the solutions to this map are real.

This is now a system of real polynomial equations, and it can be solved numerically by, for instance, homotopy continuation \cite{breidingHomotopyContinuationjlPackageHomotopy2018}. However homotopy continuation only gives floating point approximations to the solutions, and this proves nothing: the point could be near a real solution, near multiple real solutions, or near none. In order to turn this computation into a proof we need to \emph{certify} our solutions. The following result does the heavy lifting:

\begin{theorem}[{The Krawczyk test \cite{krawczykNewtonAlgorithmenZurBestimmung1969}}] Let $f\colon \C^n \to \C^n$ be a differentiable function, let $B \subseteq \C^n$ be a box centered around a point $x$, and set
\begin{align*}
    K(B) = x - Df(x)^{-1}f(x) + (I - Df(x)^{-1} Df(B))(B-x).
\end{align*}
If $K(B)$ lies in the interior of $B$, then $B$ contains a unique zero of $f$, and $Df$ is invertible there.
\end{theorem}
This check can guarantee that a simple isolated zero exists, and in the case when $f$ is real, a similar check can establish that the zero is in fact a real zero, not a complex one \cite[3.8]{breidingCertifyingZerosPolynomial2023}. The Krawczyk test can moreover be carried out on a computer using a form of mathematics called \emph{interval arithmetic}. We carry this out via \texttt{python-flint}/\texttt{Arb} \cite{johanssonArbEfficientArbitraryPrecision2017}. There is a robust literature on these and related methods, see for instance \cite{krawczykNewtonAlgorithmenZurBestimmung1969,Rump73,mooreTestExistenceSolutions1977,Smale86,rumpVerificationMethodsRigorous2010,hauensteinAlgorithm921AlphaCertified2012,johanssonArbEfficientArbitraryPrecision2017,breidingCertifyingZerosPolynomial2023}. Verification can also be done in \texttt{msolve} \cite{msolve}, although this is more costly.

Now suppose we found a real quintic threefold and we certified that it had 2875 isolated real lines. The reader could still feasibly reject our theorem from two complaints:
\begin{itemize}
    \item how do we know that there aren't \emph{more} solutions?
    \item how do we know that all the solutions lie on the particular affine chart of $\Gr(2,5)$ we picked?
\end{itemize}

Both complaints are addressed by the following lemma:

\begin{lemma}\label{lem:cert-criterion}
Let $F\in\P^{125}$. Suppose $V(F)$ contains $2875$ distinct reduced\footnote{A line $\ell\subseteq V(F)$ is \emph{reduced} if $\ell$ is a reduced (isolated) point of the Fano scheme
$Z(\sigma_F)\subseteq \Gr(2,5)$, or equivalently, if the derivative $\beta_{F,\ell}\colon T_\ell\Gr(2,5)\to \Sym^5\mathcal{S}^\vee_\ell$
is an isomorphism. By \Cref{prop:Rpi-is-deg-locus-of-beta} this holds if and only if $\pi$ is \'etale at $(F,\ell)$.} lines $\ell_1,\dots,\ell_{2875}$. Then these are all the lines on $V(F)$. In particular $F\in\QF(\R)$.
\end{lemma}
\begin{proof}
Since $\pi$ is \'etale at each tuple $(F,\ell_i)$, by the inverse function theorem (working in the analytic topology), we obtain an open neighborhood $V$ of $F$ and pairwise disjoint open sets $U_i \ni (F,\ell_i)$ in $I$ for which each map $\pi_{|U_i} \to V$ is biholomorphic.

If we had some other line $\ell$ on $F$, not equal to any of the $\ell_i$, then after potentially shrinking all the $U_i$ and the $V$, we can find an open neighborhood $U$ of $(F,\ell)$ in $I$ which is disjoint from all the $U_i$. Since $I$ is irreducible, we have that the Zariski open $\pi^{-1}(\QF)$ is dense in $I$ in the analytic topology, thus $U$ contains a point $(F',\ell')$ with $\pi(F') \in \QF$. Then $V(F')$ contains one line from each of the $U_i$'s, together with the line $\ell'$, for a grand total of 2876 lines. This contradicts the assumption that $F'\in \QF$.

Thus we conclude that the Fano scheme of $V(F)$ is in fact supported on $\{\ell_1,\ldots,\ell_{2875}\}$ and moreover is reduced at each of these points.
\end{proof}

\section{Realizing the lower bound}\label{sec:lower}
In this section we exhibit an explicit quintic threefold $X_\text{min} \in \QF(\R)$ with 15 real lines. Before we do this, we take a moment to discuss the beautiful history of this lower bound.

\subsection{The signed lower bound} The lower bound of 15 comes from the world of \emph{signed real enumerative geometry}. Roughly speaking, this is a family of techniques which repair the failure of Schubert's conservation of number over $\R$, at the cost of weighting solutions to enumerative problems by a sign. One of the first major results is Segre's observation that lines on real cubic surfaces can be divided into \emph{hyperbolic} and \emph{elliptic} lines, depending on how the tangent plane varies as we traverse the line on the surface. Segre argues the number of real hyperbolic lines minus the number of real elliptic lines is always 3, in particular this establishes a lower bound on the possible number of real lines.

This can be made rigorous by use of a so-called \emph{absolute Euler class}, which is a characteristic class for real vector bundles living in twisted integral cohomology. In two papers released around the same time \cite{finashinAbundanceRealLines2013a,okonekIntrinsicSignsLower2014}, the authors compute the absolute Euler classes for the real vector bundle of lines on a degree $2d-3$ hypersurface in $\P^d$, showing that it is the double factorial $(2d-3)!!$. When $d=4$, we obtain a lower bound of 15 real lines on a real quintic threefold.

This program of weighting solutions by signs (or square classes) can be generalized to other fields using motivic homotopy theory. The quadratically enriched count of lines on quintic threefolds is in a lovely paper of Pauli \cite{Pauli-quintic3fold}.

\subsection{The lower bound is sharp} We exhibit a real quintic threefold with exactly 15 real lines, and it arises as a perturbation of the Fermat quintic. We take a moment to discuss this very unique and beautiful threefold.

\begin{definition}\label{def:fermat}
The \textit{Fermat quintic threefold} is given by the equation
\begin{align*}
    F = x_0^5 + \ldots + x_4^5.
\end{align*}
\end{definition}

Albano and Katz prove that the Fermat contains infinitely many lines \cite{albanoLinesFermatQuintic2022}. In particular they observe that, by restricting to a hyperplane of the form $x_i + \zeta_5 x_j=0$ for any (not necessarily primitive) 5th root of unity $\zeta_5$, the $x_i^5+x_j^5$ term vanishes, and we reduce to $x_{k}^5 + x_{\ell}^5 + x_{m}^5$. This contains the cone with vertex $-\zeta_5 e_i + e_j$ over the Fermat planar quintic curve, hence infinitely many lines. When $\zeta_5=1$ we get 10 real cones. Their proof argues that if $\ell$ is any line on the Fermat, it necessarily lies on one of these cones. In fact there are 375 lines which lie on exactly \emph{two} of these cones, and exactly 15 are real.

The idea for finding a quintic with the fewest number of real lines is to degenerate the Fermat slightly, trying to force as few of the cone lines as possible to be real. After a few tries, the following works:

\begin{theorem}[Certified]
\label{thm:low}
Let $\epsilon = 1/128$, and consider the quintic threefold obtained as a deformation of the Fermat:
\begin{align*}
    G_\epsilon = \left( \sum_{i=0}^4 x_i^5\right) + \epsilon \left( \sum_{i < j} (x_i-x_j)^3 \sum_{k\ne i,j} x_k^2 \right).
\end{align*}
Then $V(G_\epsilon)$ has exactly 15 real lines and 2860 complex lines.
\end{theorem}

\section{Realizing the upper bound}\label{sec:upper}

The upper bound took far more work, running on a computer cluster for about a month. We recap what was tried before finding a solution obtaining the upper bound, with the hope that this is instructive to others who would like to work on similar problems.

\subsection{Try \#1: naive hill-climbing}

The most naive thing one can think to do is pick 126 random coefficients to get a quintic threefold in $\QF(\R) \subseteq \P^{125}$ then try to see how many of its solutions are real. It's unclear how long it would take to find a quintic attaining the upper bound in this way, but heuristically speaking for any reasonable definition of randomness the chambers consisting of such quintic threefolds will have tiny volume compared to the whole space, so for our particular problem this approach is futile.

Far better is to pick a starting quintic threefold (call this the \emph{seed}) and numerically solve for its lines. We then try to cross over $D$ by making small nearby jumps in $\RP^{125}$, only passing into a chamber where the number of lines increases. This is called \emph{hill climbing}, and it is a common technique in numerical analysis. This process can be easily parallelized by letting multiple seeds run at once (we were working with 40 seeds running simultaneously) thus it is well-suited to cluster computing.

The way a jump works is we deform our quintic threefold in some direction by $\epsilon$, then solve for the lines on this new quintic threefold. We don't have to solve fresh - we can leverage homotopy continuation to homotope our previous solutions to this new one. Nevertheless at any stage of the search at a given seed, it lives inside a 125-dimensional space, so there are many possible tangent directions to move in. How do we pick one which we expect will drive up the number of real lines?

An answer comes from kinematic robotics! Dietmaier outlined, in his 1998 paper, a way to drive up the number of real solutions to a problem (in his case finding Stewart-Gough platforms with all real assembly modes) while retaining the previous real solutions \cite{dietmaierStewartGoughPlatformGeneral1998}. Inspired by Dietmaier, our algorithm takes the following shape: if we have a real quintic threefold with less than 2875 real lines, we can pick a complex conjugate pair of lines, then ask for a real change in the coefficients which would make the imaginary part of these lines vanish to first order. We then take an overshot in that direction, track solutions, and see if the number of real solutions increased. If that fails we half the direction of the jump and try again. If both of those steps fail, we try again with a different complex conjugate pair of lines. If the process fails for all complex conjugate pairs of lines, we consider ourselves at a local maximum (whether or not we actually are) and then ``kick'' the solution further away by adding on a randomized Kostlan quintic. We then try again.

This process got us from the small counts we could find locally (57-97 real lines) up to 751 in two days then to 1071 two days after that. This process stalled at 1071 for about a week. This is some evidence for the heuristic that the chambers with more real lines are tiny - small kicks away from perfectly decent quintics would lose hundreds of lines at once.

\subsection{Try \#2: working within a symmetric family, or Maslow's hammer} The expectation here is that, by preserving symmetry, lines will group together in orbits over the reals or complex numbers. These families are very much not in general position with respect to the walls, so we don't see the generic wall-crossing behavior of $\pm2$, instead we will see more substantial jumps. This is one upshot, provided the $\pm$ is more $+$ than $-$. The other upshot is that insisting on symmetry dramatically reduces the search space, so we could anticipate that hill-climbing with Dietmaier's algorithm would run faster.

There are a number of real symmetries we could try to study - Oguiso and Yu have worked out the symmetry groups for smooth complex quintic threefolds \cite{oguisoAutomorphismGroupsSmooth2019}, and although we don't care about smoothness as much here, we can still try to work within some of the families they identify. While $A_5$ and $S_5$ families have a 7-dimensional search space, they don't have 2875 reduced lines so they are unusable, but other families gave immediate payoffs:
\begin{center}
\begin{tabular}{c | c| c}
    family & dimension of search space & result \\
    \hline
    $C_5$ & 26 & no significant progress \\
    $D_5$ & 16 & $75\to 865$ in 15 minutes, 2115 overnight \\
    $F_{20}$ & 9 & $135 \to 1895$ in 15 minutes, 2835 overnight
\end{tabular}
\end{center}
Here $F_{20}$ is the Frobenius group of order 20, which here is the group $\text{AGL}(1,5)$ of affine maps of $\mathbb{F}_5$ acting on the coordinates of $\P^4$ as follows:
\begin{align*}
    F_{20} = \left\langle
        \begin{pmatrix}
            0 & 1 & 0 & 0 & 0 \\
            0 & 0 & 1 & 0 & 0 \\
            0 & 0 & 0 & 1 & 0 \\
            0 & 0 & 0 & 0 & 1 \\
            1 & 0 & 0 & 0 & 0
        \end{pmatrix},
        \begin{pmatrix}
            1 & 0 & 0 & 0 & 0 \\
            0 & 0 & 1 & 0 & 0 \\
            0 & 0 & 0 & 0 & 1 \\
            0 & 1 & 0 & 0 & 0 \\
            0 & 0 & 0 & 1 & 0
        \end{pmatrix}\right\rangle \le \PGL_5(\R).
\end{align*}
The $F_{20}$ family was by far the most promising, getting us 40 away from the upper bound. Unfortunately it stayed at 2835 and never got any higher. The lines were laid out as an $F_{20}$-set as follows:
\begin{align*}
    126[F_{20}/e] + [F_{20}/C_4] + 35[F_{20}/C_2].
\end{align*}
The lines with trivial and $C_4$ isotropy were all real. Among the 350 lines with $C_2$ isotropy, they were divided into 5 groups of 70 depending on the 5 different order two elements in $F_{20}$. Within each of these 70 we could only find 62 which were real, and a more randomized hill climbing never increased this count any further. It is still unclear whether an $F_{20}$-symmetric real quintic threefold can have more than 2835 real lines, it would be interesting to know the answer.

\subsection{Try \#3: degeneration from planes} With the $F_{20}$ idea stalled out, we needed a new approach. When Segre studied lines on real cubic surfaces in the 40's, he did it by deforming them to unions of hyperplanes. There is a combinatorial approach to counting curves on hypersurfaces via such degenerations - this is inspired by work of Katz \cite{katzDegenerationsQuinticThreefolds1983} (see also this unpublished paper of Nishinou \cite{nishinouCountingCurvesDegeneration2015}).

Consider a quintic form $f\in V_5$, and study the quintic threefold
\begin{align*}
    X_t = x_0x_1x_2x_3x_4 + tf,
\end{align*}
where $t$ is a real parameter. As $t\to 0$ the quintic degenerates into a union of hyperplanes. Let $H_i = \{x_i=0\}$ be one of these hyperplanes. Inside this 3-dimensional hyperplane, we have $4$ faces $H_i\cap H_j$, meeting along six edges $H_i\cap H_j\cap H_k$, giving a tetrahedron. We can ask: which lines $\ell \subseteq H_i$ are limits of lines on $X_t$?

Picking two points $p,q\in H_i$, we can parametrize a line as
\begin{align*}
    \ell  = \{up +vq\}_{[u:v]\in \P^1} \subseteq H_i.
\end{align*}
If $\ell$ is a limit of a line in $X_t$, we can think about $p$ and $q$ as functions of $t$, where $p(t)$ and $q(t)$ span a line on $X_t$, and $p(0) = p$ and $q(0) = q$. We can approximate $\ell$ on $X_t$ by its first order differential at $t$. That is, we can write
\begin{align*}
    \ell_t \colon [u,v] \to up(0) + utp'(0) + vq(0) + vtq'(0).
\end{align*}
Since $p_i = q_i = 0$, the $i$th coordinate is $t$ times a linear form in $u$ and $v$:
\begin{align*}
    x_i = t(p_i'(0)u + q_i'(0)v) =: t\lambda(u,v).
\end{align*}
Any other coordinate $x_j$ for $j\ne i$ is given by
\begin{align*}
    x_j = up_j + vq_j + t(up_j'(0) + vq_j'(0)).
\end{align*}
Plugging these into $X_t$, we get the restricted equation for $X_{t\mid \ell_t}$, which is
\begin{align*}
    t \left( \lambda(u,v) \prod_{j\ne i}x_j + f\right)_{\ell_t} + O(t^2) = 0.
\end{align*}
Dividing by $t$ and setting it equal to zero we get that
\begin{align*}
    \lambda \prod_{j\ne i}x_j + f = 0 \text{ along }\ell.
\end{align*}
This is an equality of binary quintics along $\ell$. We can then solve for $\lambda$ in terms of the four points of intersection $\ell \cap H_j$. After doing this, we obtain the following:

\begin{proposition} 
    A line $\ell \subseteq H_i$ is a limit line of $X_t$ if and only if $\ell$ misses all the edges $H_i\cap H_j \cap H_k$ and $\ell$ intersects the four plane quintic curves $\{f=0\}\cap H_i\cap H_j$.
\end{proposition}

For generic $f$, each hyperplane $H_i$ gives exactly 575 lines satisfying the conditions of the proposition. Each system is square, and the systems have some overlap. Nevertheless we can expect that if $f$ is real and all 2875 lines are real nondegenerate solutions to the above, then for sufficiently small $t$ we will see that $X_t\in \QF(\R)$ with all 2875 of its lines real.

This motivates us to hill climb for $f$ in the problem above. This becomes much simpler (we probably should have done this from the beginning). At the end we obtain a certified solution.

\subsection{The upper bound is sharp}
\begin{theorem}[Certified]
\label{thm:high}
Let $F$ be the quintic threefold
\[
  F = x_0x_1x_2x_3x_4 + t(L_1L_2L_3L_4L_5 + \epsilon g),
\]
where the $L_i$ are linear forms below, $g$ is a quintic, $t = 2^{-47}$ and $\epsilon = 2^{-60}$. The forms are given dyadically as
{\small
\allowdisplaybreaks
\begin{align*}
L_{1} ={}& -2669373918683\cdot 2^{-54}\,x_{0} + 2844428917437\cdot 2^{-51}\,x_{1} - 274877683507\cdot 2^{-38}\,x_{2} \\
&\quad {}- 138982213817\cdot 2^{-51}\,x_{3} + 2369681452667\cdot 2^{-55}\,x_{4} \\
L_{2} ={}& -1333592439\cdot 2^{-44}\,x_{0} + 1589808745043\cdot 2^{-41}\,x_{1} - 12153445906713\cdot 2^{-44}\,x_{2} \\
&\quad {}+ 8229557088053\cdot 2^{-51}\,x_{3} - 1923136027\cdot 2^{-38}\,x_{4} \\
L_{3} ={}& 68179291049\cdot 2^{-36}\,x_{0} - 8805821329235\cdot 2^{-46}\,x_{1} + 13566531708065\cdot 2^{-56}\,x_{2} \\
&\quad {}- 16801820006429\cdot 2^{-56}\,x_{3} + 232485669647\cdot 2^{-51}\,x_{4} \\
L_{4} ={}& -7326986722063\cdot 2^{-56}\,x_{0} - 208732791821\cdot 2^{-41}\,x_{1} - 6336903\cdot 2^{-37}\,x_{2} \\
&\quad {}+ 3791747235\cdot 2^{-32}\,x_{3} - 63220798691\cdot 2^{-37}\,x_{4} \\
L_{5} ={}& -1576766541635\cdot 2^{-41}\,x_{0} - 3049284555751\cdot 2^{-42}\,x_{1} + 9414439943\cdot 2^{-47}\,x_{2} \\
&\quad {}- 8574500166725\cdot 2^{-47}\,x_{3} + 5364839660475\cdot 2^{-47}\,x_{4}
\end{align*}
}
and
{\small
\allowdisplaybreaks
\begin{align*}
g ={}& -6269\cdot 2^{-41}\,x_0^{5} + 1208443\cdot 2^{-37}\,x_0^{4}x_1 - 1879\cdot 2^{-26}\,x_0^{4}x_2 \\
&\quad {}- 213606777\cdot 2^{-44}\,x_0^{4}x_3 - 194274909\cdot 2^{-43}\,x_0^{4}x_4 + 157941579\cdot 2^{-38}\,x_0^{3}x_1^{2} \\
&\quad {}+ 3692807\cdot 2^{-26}\,x_0^{3}x_1x_2 + 27151753\cdot 2^{-34}\,x_0^{3}x_1x_3 + 34804565\cdot 2^{-35}\,x_0^{3}x_1x_4 \\
&\quad {}- 8443869\cdot 2^{-27}\,x_0^{3}x_2^{2} - 40171\cdot 2^{-19}\,x_0^{3}x_2x_3 - 39922743\cdot 2^{-28}\,x_0^{3}x_2x_4 \\
&\quad {}- 3878263\cdot 2^{-35}\,x_0^{3}x_3^{2} - 126732795\cdot 2^{-35}\,x_0^{3}x_3x_4 + 16196451\cdot 2^{-39}\,x_0^{3}x_4^{2} \\
&\quad {}- 1473967\cdot 2^{-28}\,x_0^{2}x_1^{3} - 228786999\cdot 2^{-32}\,x_0^{2}x_1^{2}x_2 - 107398139\cdot 2^{-34}\,x_0^{2}x_1^{2}x_3 \\
&\quad {}- 564547\cdot 2^{-26}\,x_0^{2}x_1^{2}x_4 + 193179705\cdot 2^{-31}\,x_0^{2}x_1x_2^{2} - 3460041\cdot 2^{-35}\,x_0^{2}x_1x_3^{2} \\
&\quad {}+ 84393067\cdot 2^{-35}\,x_0^{2}x_1x_4^{2} + 49337\cdot 2^{-21}\,x_0^{2}x_2^{3} + 587\cdot 2^{-12}\,x_0^{2}x_2^{2}x_3 \\
&\quad {}+ 1003\cdot 2^{-12}\,x_0^{2}x_2^{2}x_4 - 62759\cdot 2^{-27}\,x_0^{2}x_2x_3^{2} - 241465719\cdot 2^{-42}\,x_0^{2}x_2x_4^{2} \\
&\quad {}- 68799285\cdot 2^{-40}\,x_0^{2}x_3^{3} - 247340901\cdot 2^{-37}\,x_0^{2}x_3^{2}x_4 + 261475713\cdot 2^{-37}\,x_0^{2}x_3x_4^{2} \\
&\quad {}- 171202827\cdot 2^{-42}\,x_0^{2}x_4^{3} - 91605469\cdot 2^{-34}\,x_0x_1^{4} + 181971121\cdot 2^{-33}\,x_0x_1^{3}x_2 \\
&\quad {}- 162271\cdot 2^{-25}\,x_0x_1^{3}x_3 - 150784671\cdot 2^{-34}\,x_0x_1^{3}x_4 + 189723\cdot 2^{-23}\,x_0x_1^{2}x_2^{2} \\
&\quad {}- 760717\cdot 2^{-30}\,x_0x_1^{2}x_3^{2} + 89813343\cdot 2^{-35}\,x_0x_1^{2}x_4^{2} + 1251609\cdot 2^{-26}\,x_0x_1x_2^{3} \\
&\quad {}- 3864617\cdot 2^{-36}\,x_0x_1x_3^{3} - 181146591\cdot 2^{-40}\,x_0x_1x_4^{3} + 119\cdot 2^{-26}\,x_0x_2^{4} \\
&\quad {}- 65\cdot 2^{-14}\,x_0x_2^{3}x_3 - 431\cdot 2^{-16}\,x_0x_2^{3}x_4 + 9805\cdot 2^{-24}\,x_0x_2^{2}x_3^{2} \\
&\quad {}+ 585\cdot 2^{-20}\,x_0x_2^{2}x_4^{2} + 38537\cdot 2^{-26}\,x_0x_2x_3^{3} + 153865681\cdot 2^{-38}\,x_0x_2x_4^{3} \\
&\quad {}- 2468825\cdot 2^{-39}\,x_0x_3^{4} - 135036463\cdot 2^{-40}\,x_0x_3^{3}x_4 + 122247131\cdot 2^{-39}\,x_0x_3^{2}x_4^{2} \\
&\quad {}- 102492169\cdot 2^{-40}\,x_0x_3x_4^{3} + 35011537\cdot 2^{-44}\,x_0x_4^{4} + 207440205\cdot 2^{-37}\,x_1^{5} \\
&\quad {}- 81307057\cdot 2^{-27}\,x_1^{4}x_2 - 837999\cdot 2^{-27}\,x_1^{4}x_3 + 82912703\cdot 2^{-34}\,x_1^{4}x_4 \\
&\quad {}+ 77293691\cdot 2^{-27}\,x_1^{3}x_2^{2} - 74427645\cdot 2^{-27}\,x_1^{3}x_2x_3 - 1\,x_1^{3}x_2x_4 \\
&\quad {}- 1516957\cdot 2^{-33}\,x_1^{3}x_3^{2} - 3187025\cdot 2^{-29}\,x_1^{3}x_3x_4 - 167259763\cdot 2^{-38}\,x_1^{3}x_4^{2} \\
&\quad {}- 3354021\cdot 2^{-29}\,x_1^{2}x_2^{3} + 77943257\cdot 2^{-27}\,x_1^{2}x_2^{2}x_3 + 3913613\cdot 2^{-22}\,x_1^{2}x_2^{2}x_4 \\
&\quad {}- 34334557\cdot 2^{-29}\,x_1^{2}x_2x_3^{2} + 222648719\cdot 2^{-30}\,x_1^{2}x_2x_4^{2} + 18121873\cdot 2^{-39}\,x_1^{2}x_3^{3} \\
&\quad {}- 2836853\cdot 2^{-32}\,x_1^{2}x_3^{2}x_4 + 3111411\cdot 2^{-34}\,x_1^{2}x_3x_4^{2} + 59007209\cdot 2^{-42}\,x_1^{2}x_4^{3} \\
&\quad {}+ 58881\cdot 2^{-34}\,x_1x_2^{4} + 3471305\cdot 2^{-27}\,x_1x_2^{3}x_3 - 15345\cdot 2^{-20}\,x_1x_2^{3}x_4 \\
&\quad {}+ 268410463\cdot 2^{-32}\,x_1x_2^{2}x_3^{2} - 48947\cdot 2^{-18}\,x_1x_2^{2}x_4^{2} + 246421745\cdot 2^{-36}\,x_1x_2x_3^{3} \\
&\quad {}- 83647061\cdot 2^{-33}\,x_1x_2x_4^{3} + 462161\cdot 2^{-39}\,x_1x_3^{4} + 53212441\cdot 2^{-40}\,x_1x_3^{3}x_4 \\
&\quad {}- 44661605\cdot 2^{-39}\,x_1x_3^{2}x_4^{2} + 132300495\cdot 2^{-42}\,x_1x_3x_4^{3} + 3399819\cdot 2^{-43}\,x_1x_4^{4} \\
&\quad {}- 65\cdot 2^{-39}\,x_2^{5} - 997843\cdot 2^{-37}\,x_2^{4}x_3 + 23317\cdot 2^{-33}\,x_2^{4}x_4 \\
&\quad {}+ 265958087\cdot 2^{-37}\,x_2^{3}x_3^{2} - 361149\cdot 2^{-27}\,x_2^{3}x_3x_4 + 3318999\cdot 2^{-32}\,x_2^{3}x_4^{2} \\
&\quad {}- 32697669\cdot 2^{-33}\,x_2^{2}x_3^{3} + 1685439\cdot 2^{-26}\,x_2^{2}x_3^{2}x_4 - 224162425\cdot 2^{-33}\,x_2^{2}x_3x_4^{2} \\
&\quad {}+ 2003119\cdot 2^{-28}\,x_2^{2}x_4^{3} + 86699019\cdot 2^{-42}\,x_2x_3^{4} + 197501061\cdot 2^{-36}\,x_2x_3^{3}x_4 \\
&\quad {}- 3053805\cdot 2^{-30}\,x_2x_3^{2}x_4^{2} + 71093\cdot 2^{-27}\,x_2x_3x_4^{3} + 82520539\cdot 2^{-40}\,x_2x_4^{4} \\
&\quad {}+ 20183\cdot 2^{-43}\,x_3^{5} + 1485523\cdot 2^{-44}\,x_3^{4}x_4 - 363397\cdot 2^{-41}\,x_3^{3}x_4^{2} \\
&\quad {}+ 182393\cdot 2^{-41}\,x_3^{2}x_4^{3} - 14651\cdot 2^{-44}\,x_3x_4^{4} - 1358675\cdot 2^{-48}\,x_4^{5}
\end{align*}}
Then $F$ has exactly 2875 lines, all of them real.
\end{theorem}

\begin{remark} We note that this upper bound is far beyond the expected value, and would likely never be found by random sampling. Indeed via the methods in \cite{basuRandomFieldsEnumerative2019} one can estimate the expected number of lines on a random Kostlan quintic threefold which are real to be $58.43 \pm 0.04$, about $2\%$ of the total.
\end{remark}

\bibliography{q3f.bib}
\bibliographystyle{amsalpha}
\end{document}